%% file: Ghezzi2026b.tex
\documentclass[letterpaper, 10pt, conference]{ieeeconf}
\IEEEoverridecommandlockouts
 
\usepackage{amsmath, amssymb, amsfonts, mathtools}
\usepackage{dsfont}
\usepackage{algorithmic}
\usepackage[short]{optidef}
\usepackage{graphicx}
\usepackage{textcomp}
\usepackage{xcolor}
\usepackage{booktabs}
\usepackage{multirow}
\usepackage{pifont} %
\usepackage{comment}
\usepackage[hidelinks]{hyperref}
\usepackage{flushend}

\input{wordings.tex}

\newtheorem{remark}{Remark}

\newtheorem{proof}{Proof}

\DeclareMathSymbol{\shortminus}{\mathbin}{AMSa}{"39}

\newcommand{\acados}{\texttt{acados}}
\newcommand{\blasfeo}{\texttt{BLASFEO}}
\newcommand{\flexe}{\texttt{FLEX-E}}
\newcommand{\zbb}{\mathbb{Z}}
\newcommand{\rbb}{\mathbb{R}}
\newcommand{\bcal}{\mathcal{B}}
\newcommand{\ncal}{\mathcal{N}}

\def\BibTeX{{\rm B\kern-.05em{\sc i\kern-.025em b}\kern-.08em
T\kern-.1667em\lower.7ex\hbox{E}\kern-.125emX}}

\begin{document}

\title{\bf \flexe: a structure-exploiting linear feasibility solver for embedded optimization}
\author{{Andrea Ghezzi$^{1}$, Jonathan Frey$^{1}$,  Anton Pozharskiy$^{1}$, Gianluca Frison$^{1,2}$, Moritz Diehl$^{1,3}$}
\thanks{$^1$ Department of Microsystems Engineering (IMTEK), University of Freiburg,~79110 Freiburg,~Germany}
\thanks{$^2$ Mosek ApS, 2100 Copenhagen, Denmark}
\thanks{$^3$ Department of Mathematics, University of Freiburg}
\thanks{Correspondent: \tt andrea.ghezzi@imtek.uni-freiburg.de}
\thanks{This research was supported by DFG via projects 504452366 (SPP 2364), 560056112 (robust MPC), 535860958 (ALeSCo) and 525018088 (MAWERO), by BMWK via 03EN3054B, and by the EU via ELO-X 953348.}
\thanks{Parts of the implementation were developed with the assistance of an AI coding assistant; all code was reviewed and tested by the authors.}}
\maketitle

\begin{abstract}

We present \flexe, a dedicated Phase-I simplex solver for dense linear feasibility problems arising in embedded optimization.
The solver exploits singleton columns induced by slack variables in the feasibility problem.
This allows one to factorize only a block of the basis matrix which contains original variables, reducing computational cost.
Infeasibility is reported only with a verified Farkas certificate, and a short dual simplex phase detects many infeasible problems within a few iterations.
For embedded deployment, \flexe{} is integrated into the \acados{} framework using preallocated memory and \blasfeo{} linear algebra.
On random LPs with up to hundreds of variables and constraints, \flexe{} is faster than GLPK, HiGHS, and Gurobi in six of eight problem classes, with the largest advantage on small problems and on infeasible problems where the dual phase finds a certificate early.
Used as a feasibility stage before an interior-point solver for condensed model predictive control problems, it certifies infeasibility of all 69 infeasible problems in our test set, at a median overhead of 8\,\% on feasible problems.
\end{abstract}

\section{Introduction}

Linear and quadratic programs are fundamental tools for constrained decision-making, with applications ranging from resource allocation to real-time control.
Although optimization algorithms are typically evaluated by their ability to compute an optimal solution, determining whether the constraints admit a solution is an important computational task in its own right.
A reliable solver must distinguish infeasibility from inconclusive termination: a large residual, an iteration limit, or a failed factorization does not establish that the constraints are inconsistent.
A linear feasibility problem arises both as a standalone problem and as a subproblem within more general optimization procedures.
In particular, the feasibility of a quadratic program (\acsu{QP}) with affine constraints depends only on its constraint set, irrespective of the quadratic objective, and can therefore be investigated using linear feasibility methods.
For linear constraint systems, Farkas' lemma provides the theoretical basis for an infeasibility certificates~\cite{Chvatal1983}.

\paragraph*{Feasibility detection in LP and QP solvers}
Classical simplex methods obtain an initial feasible basis through a Phase-I procedure that minimizes a measure of infeasibility~\cite{Chvatal1983,Nocedal2006}.
A positive optimal value establishes infeasibility, and the associated dual information can yield a certificate.
Production LP codes avoid artificial variables and minimize a piecewise-linear sum of bound violations over a slack basis, with ratio tests that may pass several breakpoints~\cite{Wolfe1965,Fourer1985,Maros1986,Maros2003book}.
Feasibility restoration also plays an important role in active-set QP methods, although initialization requirements and the treatment of inconsistent constraints depend on the algorithm~\cite{Nocedal2006,Goldfarb1983,Gill1991,Arnstrom2022}.

For interior-point methods, homogeneous self-dual formulations embed the primal and dual problems into an augmented system that can yield optimal solutions or certificates of infeasibility and unboundedness~\cite{Ye1994,Andersen2000}, an approach also used in the conic solver Clarabel~\cite{Goulart2024}.
A homogeneous formulation for infeasibility detection in convex QPs is proposed in~\cite{Raghunathan2021}.
Certificate-based detection is also available in first-order methods: for convex QPs, OSQP detects primal and dual infeasibility through conditions on the iterates of its operator-splitting algorithm~\cite{Raghunathan2015,Banjac2019,Stellato2020}.
These approaches offer different trade-offs in numerical accuracy, initialization, computational cost, and certificate generation.

\paragraph*{Relevance to model predictive control}
In \ac{MPC}, a constrained optimization problem is solved repeatedly using updated state information~\cite{Rawlings2017}.
In practical implementations, disturbances outside the assumed model, state-estimation errors, changing constraints, or an inadmissible initial condition can produce an infeasible optimization problem.
Distinguishing infeasibility from a numerical solver failure supports diagnostics, constraint relaxation, and the selection of a separately designed fallback controller.
A dedicated feasibility stage can be useful when feasibility is the primary query or the subsequent solver lacks the required infeasibility information, but it adds overhead on feasible instances unless offset by other benefits like an improved initialization.

The \acados{} framework~\cite{Verschueren2021} supports the deployment of \ac{MPC} on embedded platforms, where memory usage and execution time are important considerations.
QPs arise directly in linear \ac{MPC} and as subproblems in nonlinear \ac{MPC}, especially in the real-time iteration scheme~\cite{Diehl2005}.
We focus on dense QPs obtained by condensing finite-horizon \acp{OCP}, whose constraint systems can contain many more inequality rows than decision variables.
This structure motivates a feasibility solver that exploits singleton slack columns to reduce the dimension of the basis factorization, as sparse LP codes do when they factorize only the kernel of the basis~\cite{Suhl1990} and as partitioned and Schur-complement basis updates do~\cite{Bisschop1977,Gill1984sparse}.

\paragraph*{Contributions}
The individual techniques used in \flexe{} are known in the LP literature, but we are not aware of an open-source solver that combines them for small dense feasibility problems arising in~\ac{MPC}.
We present \flexe{}, a dedicated Phase-I simplex solver for this setting.
First, we adapt the classical partitioned-basis representation~\cite{Bisschop1977,Gill1984bounds} to a dense LU factorization of only the basic original variables, maintained by bordered and Fletcher--Matthews updates~\cite{Fletcher1984}.
Second, \flexe{} reports infeasibility only after a Farkas certificate passes a check with a rounding-error safeguard, and accepts a feasible point only after validating it against the original constraints.
A short dual phase, whose length adapts to the fraction of initially violated rows, finds such certificates early on strongly infeasible problems.
Third, \flexe{} reads the dense-QP data of \acados{} directly, without splitting or translating variables, uses preallocated memory and \blasfeo{} kernels~\cite{Frison2018}, and is available as a feasibility stage in the dense-QP interface of \acados{} under the permissive BSD 2-Clause license.
Finally, we compare \flexe{} with GLPK, HiGHS, and Gurobi on random LPs, and quantify the benefit and overhead of the feasibility stage before an interior-point QP solver on condensed \ac{OCP}s.

\section{Problem formulation}\label{sec:problem}
Consider the linear feasibility problem
\begin{subequations}\label{eq:original_feasibility}
\begin{align}
    Ax &= b, \\
    \ell_g \leq Cx &\leq u_g, \\
    \ell_x \leq x &\leq u_x,
\end{align}
\end{subequations}
where $x\in\mathbb{R}^{n}$, $A\in\mathbb{R}^{p\times n}$, and $C\in\mathbb{R}^{q\times n}$.
A missing lower or upper bound is represented by $-\infty$ or $+\infty$, respectively.
Thus, the formulation includes lower-bounded, upper-bounded, two-sided, fixed, and free variables, as well as one-sided generic constraints.
Finite lower bounds may be negative, and no translation or splitting of the original variables is required.

For every row of $A$ and every generic constraint with at least one finite side, we introduce one slack variable $s_i$ that equals the current value of the constraint:
\begin{subequations}\label{eq:slacks}
\begin{align}
    A_i x - s_i &= b_i, && s_i \in [0, 0],\\
    C_j x - s_{p+j} &= 0, && s_{p+j} \in [\ell_{g,j}, u_{g,j}].
\end{align}
\end{subequations}
The slack variables do not relax the constraints.
For any $x$, the conditions~\eqref{eq:slacks} are satisfied by $s_i=A_ix-b_i$ and $s_{p+j}=C_jx$, so they impose no condition on $x$, and each original constraint becomes the bound on its slack variable.
For instance, $s_i\in[0,0]$ holds if and only if $A_ix=b_i$, and a two-sided generic constraint is represented by a single boxed slack variable.
Hence, every constraint is a variable bound, and its violation is the distance of the slack variable from its bounds, e.g., $|A_ix-b_i|$ for an equality.
This is what Phase~I below exploits: the rows are always kept satisfied, and only bound violations are allowed and minimized.
Collecting $z=(x,s)$ gives the equivalent bounded equality system
\begin{equation}\label{eq:bounded_equality_system}
    Mz=h,
    \qquad \ell\leq z\leq u,
    \qquad
    M=
    \begin{bmatrix}
        \widehat{A} & -I_m
    \end{bmatrix},
\end{equation}
where $\widehat{A}\in\rbb^{m\times n}$ stacks the retained rows of $A$ and $C$, $h = (b, 0)$, and $m\leq p+q$.
The bounds on $x$ are the original bounds $\ell_x,u_x$.
Variable bounds do not introduce additional rows, and only the block $\widehat{A}$ of the original variables needs to be stored.

\subsection{Piecewise-linear Phase-I objective}

Following the piecewise-linear infeasibility approach~\cite[\S 8]{Nazareth1987}, see also~\cite{Fourer1985}, the Phase I maintains the equality constraints exactly while allowing temporary violations of variable bounds.
For each variable $z_j, j \in \zbb_1^{n+m}$, define
\begin{align}\label{eq:component_violation}
    \begin{split}
    \psi_j(z_j)
    &=
    \begin{cases}
        \max\{0,\ell_j-z_j\}, & \ell_j\in\mathbb{R},\\
        0, & \ell_j=-\infty
    \end{cases} \\
    &+
    \begin{cases}
        \max\{0,z_j-u_j\}, & u_j\in\mathbb{R},\\
        0, & u_j=+\infty.
    \end{cases}
    \end{split}
\end{align}
The optimization problem encoding feasibility of \eqref{eq:original_feasibility} is
\begin{equation}\label{eq:phase_one}
    \min_{z}\;
    \Phi(z):=\sum_{j=1}^{n+m}\psi_j(z_j)
    \quad
    \text{subject to } Mz=h.
\end{equation}
The objective is convex, piecewise affine, and nonnegative.
A point satisfying $Mz=h$ solves the original feasibility problem if and only if $\Phi(z)=0$.
Variables are penalized only when they violate an actual bound, for instance a value $x_i=-3$ contributes no violation when its only bound is $x_i\geq-5$.
A free variable has $\psi\equiv0$, while the slack variable of an equality contributes $|s_i|$.

\begin{remark}
    In contrast to the textbook Phase I in~\cite{Nocedal2006}, and as in production bounded-variable simplex codes~\cite{Maros2003book,Bixby1992}, the chosen Phase I has three advantages.
    First, it does not introduce \emph{artificial variables} to make the problem feasible.
    Second, the cost formulation allows negative finite lower bounds, avoiding translation or splitting of the original variables.
    Third, a two-sided constraint is represented by a single row and slack variable, so the number of rows does not double.
\end{remark}

\section{Algorithm}
The simplex method can be viewed as an active-set method for problems with linear objective and constraints~\cite{Nocedal2006}.
Since the $m$ rows of $Mz=h$ are linearly independent, a vertex of~\eqref{eq:bounded_equality_system} is obtained by fixing $n$ variables at one of their bounds, i.e., by selecting an active set of $n$ bound constraints, and solving the equalities for the remaining $m$ variables.
The fixed variables are called \emph{nonbasic}, and the $m$ variables that are determined by the equalities are called \emph{basic}; the nonsingular square matrix formed by their columns is the \emph{basis}.
As in active-set QP solvers, each iteration changes the active set by one element: \emph{pricing} uses the dual multipliers of the active bounds to select a nonbasic variable whose release decreases the objective, and a \emph{ratio test} determines how far it can move and which basic variable reaches a bound and becomes nonbasic.
Since only one column of the basis changes per iteration, its factorization can be updated at low cost instead of being recomputed.
In contrast to a standard simplex method, where all iterates satisfy the bounds, in Phase~I the basic variables may violate their bounds, and the objective $\Phi$ measures this violation.
In the following, we describe how \flexe{} solves problem \eqref{eq:phase_one}.

\subsection{Basis representation and initialization}
Let $\bcal$ and $\ncal$ be the basic and nonbasic index sets, with $|\bcal|=m$, and let $B=M_{:,\bcal}, N=M_{:,\ncal}$ be the basic and nonbasic columns of the matrix $M$.
Similarly, we denote with $z_\bcal$ and $z_\ncal$ the vectors of basic and nonbasic variables, respectively.

At initialization all slack variables are basic, giving $B=-I_m$, while the original variables $x$ are nonbasic, i.e., $z_\ncal = x$.
Each original variable is initialized at the point of its bound interval closest to zero, i.e., $x_j=\min\{\max\{0,\ell_j\},u_j\}$.
Hence, $x_j=\ell_j$ if $\ell_j\geq0$, $x_j=u_j$ if $u_j\leq0$, and $x_j=0$ otherwise, which includes free variables.
In this last case, the variable is nonbasic but not at a bound, and it may later move in either direction: it is free if both bounds are infinite, and \emph{superbasic}~\cite{Murtagh1978} if at least one bound is finite.
In this way, the nonbasic variables are always feasible and they do not contribute to the objective, which can therefore be simplified to
\begin{equation}
    \Phi(z)
    =
    \sum_{j\in\bcal}\psi_j(z_j).
\end{equation}

\subsection{Primal solve}

Since the nonbasic variables are fixed at known values, $Mz=Bz_\bcal+Nz_\ncal=h$ determines the basic values as the solution of
\begin{equation}\label{eq:basic_solution}
    Bz_{\bcal}
    =
    h-Nz_{\ncal} =: h_{\mathrm{eff}}.
\end{equation}
Unlike a primal-feasible simplex iterate, this point may violate the bounds on its basic variables.
At the start, $B=-I_m$ gives $h_\mathrm{eff}=h-\widehat{A}x$ and $z_\bcal=s=\widehat{A}x-h$, i.e., the slack variables equal the current value of the constraints.
Recomputing $h_{\mathrm{eff}}$ costs a product with $\widehat{A}$ which generally is an $O(mn)$ operation, but between two iterations only a few nonbasic values change.
Therefore, $h_\mathrm{eff}$ is updated incrementally: each nonbasic variable $z_j$ contributes the term $z_jM_{:,j}$ to $Nz_\ncal$, so if $z_j$ changes by $\delta$, e.g., in a bound flip, then $h_\mathrm{eff}\leftarrow h_\mathrm{eff}-\delta M_{:,j}$.
In a basis exchange, the entering variable becomes basic, so its term is removed from $Nz_\ncal$, i.e., added back to $h_\mathrm{eff}$.
Conversely, the leaving variable becomes nonbasic at the bound it reaches, and its term at that bound value is subtracted from $h_\mathrm{eff}$.
Each such update costs $O(m)$ for an original column and $O(1)$ for a slack column.
To limit the accumulation of rounding errors, $h_{\mathrm{eff}}$ is rebuilt from scratch every 64 exchanges or bound flips and before a feasible point is accepted.
Similarly, $z_\bcal$ is not obtained by solving~\eqref{eq:basic_solution} at every iteration, but updated along the step of the ratio test, see~\eqref{eq:phase_one_path} below, and recomputed from~\eqref{eq:basic_solution} only after a rebuild of $h_\mathrm{eff}$.

\subsection{Dual solve and pricing}
For each basic variable $z_j, j \in \bcal$, choose a subgradient
\begin{align}
    g_j\in\partial\psi_j(z_j) =
    \begin{cases}
        -1 &\text{ if } z_j < \ell_j,\\
        0  &\text{ if } \ell_j \le z_j \le u_j, \\
        1  &\text{ if } z_j > u_j.
    \end{cases}
\end{align}
Let $g_\bcal$ be a vector storing all the subgradients $g_j, j\in \bcal$, and let $\lambda \in \rbb^{m}$ be the vector of dual variables associated with fulfillment of the bounds on the basic variables which can be computed as
\begin{equation}\label{eq:phase_one_dual_solve}
    B^\top\lambda=g_{\bcal}.
\end{equation}
Now, using $\lambda$ we can \emph{price} the nonbasic variables as
\begin{equation}\label{eq:pricing}
    \rho=-N^{\top}\lambda,
\end{equation}
where $\rho \in \rbb^{n}$ stores the pricing quantities.
Since we allow variables with arbitrary bounds, we also introduce a movement sign $\sigma\in\{-1,+1\}^{n}$ such that a variable at its lower bound increases ($\sigma_j = 1$), a variable at its upper bound decreases ($\sigma_j = -1$), and a free or superbasic variable moves in the descent direction $\sigma_j = -\mathrm{sign}(\rho_j)$.
Fixed variables are never priced.
The entering variable has index $e = \arg \min_{j \in \ncal} \sigma_j \rho_j$, provided $\sigma_e\rho_e < -\tau$ for a tolerance $\tau>0$.
For a slack column, $\rho_j=\lambda_j$ is available at no cost, and for original columns \eqref{eq:pricing} only involves the rows where $\lambda$ is nonzero.
In Phase~I, these are the rows of violated basic slack variables and of the reduced block introduced below, so the product is usually much cheaper than a dense $\widehat{A}^\top\lambda$.

Full pricing computes $\rho_j$ for all $n$ original columns, at a cost of up to $O(mn)$ per iteration.
In condensed \ac{MPC} problems, where $m$ is often several times larger than $n$, the cost of pricing exceeds the cost of the solves with the reduced basis of Sec.~\ref{sec:reduced_basis}, hence pricing dominates the iteration cost.
However, any column with $\sigma_j\rho_j<-\tau$ gives a descent direction, so obtaining the most negative one is not needed.
Therefore, for $mn>4\cdot 10^5$, \flexe{} uses \emph{partial pricing}: the slack columns, whose prices $\rho_j=\lambda_j$ are available at no cost, are scanned first, and the original columns are then priced in blocks of 64.
The scan stops at the first block that contains a candidate with $\sigma_j\rho_j<\min\{-0.1\Phi,-10^{-4}\}$, and the starting block rotates between iterations so that all columns are visited.
If no block qualifies, the best candidate found is used.

\subsection{Long-step ratio test}
For the entering variable, the direction $d=\sigma_e B^{-1}M_{:,e}$ defines the equality-preserving path
\begin{equation}\label{eq:phase_one_path}
    z_{\bcal}(\theta) =z_{\bcal}-\theta d,
    \quad
    z_e(\theta) =z_e+\theta\sigma_e,
    \quad \theta\geq0,
\end{equation}
with all other nonbasic variables unchanged.
Along \eqref{eq:phase_one_path}, $\Phi$ is a convex piecewise-linear function of $\theta$, with initial slope $\sigma_e\rho_e<0$.
Its breakpoints occur when a basic variable reaches one of its finite bounds, $\theta_i^\ell=(z_{\bcal_i}-\ell_{\bcal_i})/d_i$ and $\theta_i^u=(z_{\bcal_i}-u_{\bcal_i})/d_i$, and each crossing increases the slope by $|d_i|$.
Unlike a primal-feasible ratio test, the step may cross several bounds while $\Phi$ keeps decreasing~\cite{Wolfe1965,Fourer1985,Maros1986}, as in the long-step ratio test of GLPK~\cite{GLPK}.
\flexe{} stores the nonnegative breakpoints in a binary min-heap, built in $O(m)$, and pops them in increasing order until the slope becomes nonnegative.
Ties are broken by the smallest index.
The step is limited by the distance $\overline{\theta}_e$ of the entering variable to its opposite bound.
If $\overline{\theta}_e$ is reached first, a \emph{bound flip} is performed: the entering variable moves from one bound to the other and stays nonbasic, so the basis and its factorization are unchanged, and only $h_\mathrm{eff}$ and $z_\bcal$ are updated.
Otherwise, the basic variable of the selected breakpoint leaves the basis at that bound and is replaced by the entering variable.
Basic variables that sit on a bound and would move outward are accounted for in the initial slope, and if this corrected slope is already nonnegative a degenerate zero-step exchange is performed.

\subsection{Reduced-basis representation}
\label{sec:reduced_basis}
The basis matrix inherits the structure of $M$: a basic slack variable contributes a singleton column $-e_i$.
Let $J\subseteq\bcal$ be the $k$ basic original variables, $R_S$ the rows whose slack variable is basic, $S\subseteq\bcal$ the indices of these slack variables, and $R_K$ the remaining $k$ rows.
Ordering the basic variables as $z_\bcal=(z_J,z_S)$ and the rows as $(R_K,R_S)$ gives
\begin{equation}\label{eq:reduced_basis}
    B=
    \begin{bmatrix}
        H & 0\\
        G & -I
    \end{bmatrix},
    \;
    H=\widehat{A}_{R_K,J}\in\rbb^{k\times k},
    \;
    G=\widehat{A}_{R_S,J}.
\end{equation}
Hence, only $H$ has to be factorized, and the solves with $B$ reduce to
\begin{subequations} \label{eq:reduced_solves}
\begin{align}
    &B z_\bcal = r: && H z_J = r_{R_K}, \quad z_{S} = G z_J - r_{R_S},\\
    &B^\top \lambda = g_\bcal: && \lambda_{R_S} = -g_S, \quad H^\top\lambda_{R_K} = g_J - G^\top\lambda_{R_S},
\end{align}
\end{subequations}
at a cost of $O(k^2 + (m-k)k)$ instead of $O(m^2)$, with $k\leq\min(n,m)$.
As mentioned above, in condensed \ac{MPC} problems where $m \gg n$, and at a nearly feasible start, $k$ stays well below $m$.
Since $g_S\in\{-1,0,1\}$, $\lambda_{R_S}$ is nonzero only on violated rows, which is exploited in the product $G^\top\lambda_{R_S}$.

\flexe{} maintains an LU factorization with row pivoting of $H^\top$.
Depending on the type of the entering and leaving variable, an exchange changes $H$ in one of four ways, see Table~\ref{tab:updates}.
Instead of refactorizing $H^\top$ at cost $O(k^3)$, \flexe{} updates its triangular factors in $O(k^2)$ with the method of Fletcher and Matthews~\cite{Fletcher1984}.
To replace a column of $H^\top$, the old column is deleted and the new one is appended at the end.
Deleting the column leaves the upper triangular factor with nonzeros on its first subdiagonal, i.e., in upper Hessenberg form.
These are eliminated one at a time, each by combining two adjacent rows; if the multiplier of this elimination would exceed one in magnitude, the two rows are interchanged first, as in row pivoting, so that the update remains numerically stable.
Replacing a row of $H^\top$ is handled in the same way on the factors of $H$, a deletion uses only the elimination step, and the bordered extension appends one row and one column to the factors by two triangular solves.
A refactorization is triggered after 64 updates or when an update encounters a small pivot.

\begin{table}[t]
    \centering
    \caption{Update of the reduced factorization for each exchange.}
    \label{tab:updates}
    \vspace{-2mm}
    \begin{tabular}{@{}llcl@{}}
    \toprule
    entering & leaving & $k$ & update of $H$\\
    \midrule
    slack & slack & $k$ & replace one row \\
    original & slack & $k+1$ & border with a row and column\\
    original & original & $k$ & replace one column\\
    slack & original & $k-1$ & delete a row and a column\\
    \bottomrule
    \end{tabular}
    \vspace{-5mm}
\end{table}

\subsection{Dual phase for early infeasibility detection}
\label{sec:dual-phase}
The primal Phase I described so far reduces the bound violation $\Phi$ while keeping $Mz=h$.
The dual simplex method~\cite{Koberstein2005} works the other way around: for an LP $\min\{c^\top z : Mz=h,\ \ell\leq z\leq u\}$, it keeps the basis \emph{dual feasible}, i.e., the reduced costs $d=c - M^\top\lambda$ with $B^\top\lambda=c_\bcal$ satisfy $d_j\geq0$ for nonbasic variables at their lower bound, $d_j\leq0$ at their upper bound, and $d_j=0$ for free ones, and it removes the bound violations of the basic variables one at a time.
If the LP is infeasible, its dual is unbounded, and the dual simplex method detects this directly, often in fewer iterations than a primal Phase I needs to reach a positive minimum of $\Phi$.
Before the primal Phase I, \flexe{} therefore runs a bounded number of dual simplex iterations from the starting basis.
Since only feasibility matters, the cost $c$ is auxiliary and chosen such that the starting basis is dual feasible.
With all slack variables basic, $c_\bcal=0$ gives $\lambda=0$ and $d=c$, so it suffices to set $c_j=w_j$ for original variables at their lower bound, $c_j=-w_j$ at their upper bound, and $c_j=0$ otherwise.
The weights $w_j=\|\widehat{A}_{:,j}\|_2(1+\nu_j/2)$ are scaled by the Euclidean norm of the column, and the pseudo-random numbers $\nu_j\in[0,1)$, generated with a fixed seed, avoid ties between reduced costs, i.e., dual degeneracy, as cost perturbation does in dual simplex codes~\cite{Wunderling1996,Koberstein2005}.

Each dual iteration first selects the leaving variable, namely the basic variable $z_{\bcal_r}$ with the largest bound violation, and computes the corresponding row of $B^{-1}N$ as $\alpha=N^\top\lambda_r$ with $B^\top\lambda_r=\pm e_r$, where the sign is that of the violation.
Moving $z_{\bcal_r}$ towards its violated bound changes the duals along $\lambda_r$ and the reduced costs as $d_j-t\alpha_j$, $t\geq0$.
The \emph{dual ratio test} selects as entering variable the first nonbasic variable whose reduced cost reaches zero, i.e., the one with the smallest ratio $|d_j|/|\alpha_j|$ among those that can move in the required direction; a larger step would make the basis dual infeasible.
As in the primal ratio test, the breakpoints are processed with a heap and a boxed candidate whose full range does not yet remove the violation of $z_{\bcal_r}$ is flipped to its opposite bound instead of entering~\cite{Kostina2002,Maros2003dual,Koberstein2005}.
If no candidate exists, no change of the nonbasic variables can reduce the violation of $z_{\bcal_r}$, the dual objective is unbounded along $\lambda_r$, and $\lambda_r$ is a Farkas candidate, which is verified as described in Sec.~\ref{sec:infeasibility-cert}.
Apart from the cost vector and the reduced costs, the dual phase reuses all components of the primal one: the transposed solve~\eqref{eq:phase_one_dual_solve} for $\lambda_r$, the product~\eqref{eq:pricing} for $\alpha$, the heap of the ratio test, and the factorization updates.

Dual iterations do not aim at decreasing $\Phi$, which typically grows during the dual phase, and from a nearly feasible start the primal Phase I is usually faster.
The length of the dual phase is therefore adapted to the starting point: with $f$ the fraction of violated rows at the start, at most $\max\{8, \lceil 0.4 f^2 (m+n)\rceil\}$ dual iterations are performed.
A start that violates most rows thus receives a long dual phase, while a nearly feasible one only receives a short probe for easy certificates.
The constants are heuristic and were tuned on OCP QPs and synthetic infeasible LPs.
Afterwards, the primal Phase I continues from the current basis.
An alternative to this budget is to run the primal and dual phases concurrently and stop as soon as one of them terminates, as in the concurrent LP optimizers of commercial solvers~\cite{Gurobi}.
We do not pursue this, since embedded \ac{MPC} solvers typically run single-threaded, and the adaptive budget acts as an approximation of this strategy.

\subsection{Infeasibility certificate}
\label{sec:infeasibility-cert}
A positive optimal value of \eqref{eq:phase_one} does not by itself establish infeasibility in floating-point arithmetic.
\flexe{} reports infeasibility only after checking a Farkas certificate, following the safe-bound tests of~\cite{Neumaier2004safe} but with a floating-point rounding-error safeguard instead of interval arithmetic.
For~\eqref{eq:bounded_equality_system}, any $\lambda\in\rbb^m$ with
\begin{equation}\label{eq:gamma-cert}
    \gamma(\lambda) := h^\top\lambda - \sup_{\ell \le z \le u} (M^\top\lambda)^\top z > 0
\end{equation}
proves infeasibility, since every feasible $z$ would give $h^\top\lambda = \lambda^\top M z\leq \sup_{\ell \le z \le u} (M^\top\lambda)^\top z$.
With $q=M^\top\lambda$, the supremum is evaluated componentwise as $\sum_j \max\{q_j u_j, q_j \ell_j\}$, and it is infinite if a nonzero $q_j$ points towards a missing bound.
To be robust against cancellation, $q_j$ is treated as zero if $|q_j|\leq \tau_c\sum_i|M_{ij}\lambda_i|$, every term is charged its worst-case rounding error, and the certificate is accepted only if $\gamma$ exceeds $\tau_c$ times the sum of the absolute values of all terms in~\eqref{eq:gamma-cert}, with $\tau_c=10^{-7}$.

The Phase-I multipliers~\eqref{eq:phase_one_dual_solve} are natural candidates, and since $\rho$ is computed for pricing anyway, an inexpensive screen of $\gamma(\lambda)$ is performed at every iteration with full pricing.
In addition, every 10 iterations the row of the most violated basic variable is tested, $\lambda=B^{-\top}(\pm e_r)$, and the rows $\lambda_r$ for which the dual ratio test of Sec.~\ref{sec:dual-phase} finds no entering variable are tested as they occur.
Finally, if no entering variable exists while $\Phi>0$, the final multipliers are checked; if this check fails after two refactorizations, \flexe{} returns a failure status instead of declaring infeasibility.
Conversely, $\Phi=0$ is evaluated up to a tolerance and on incrementally updated quantities.
Hence, before success is returned, $h_\mathrm{eff}$ and $z_\bcal$ are recomputed from scratch, and the resulting $x$ is checked against the original constraints~\eqref{eq:original_feasibility} with a fresh product $\widehat{A}x$.
Each bound must hold up to $\tau_p=10^{-6}$, and each row $i$ up to $\tau_p\|\widehat{A}_{i,:}\|_2$, i.e., the violation of the row normalized to unit Euclidean norm must not exceed $\tau_p$.
This makes the test invariant to the scaling of the rows, analogous to the row-normalized test of DAQP~\cite{Arnstrom2022}, which normalizes in the metric induced by the Hessian.
If the test fails, \flexe{} returns a failure status.

\section{Implementation}
\flexe{}\footnote{\url{https://github.com/acados/acados/tree/main/acados/dense_lp}} is implemented in C and integrated into the dense QP interface of \acados{} as an optional first stage of the dense HPIPM solver~\cite{Frison2020a}.
\flexe{} is enabled by the option \texttt{with\_simplex\_feas\_detect}.
After condensing, the constraints of the dense QP are passed to \flexe{}.
Hessian and gradient of the cost are not used.
If \flexe{} certifies infeasibility, the solver returns an infeasibility status immediately and otherwise calls HPIPM.

All dense linear algebra is performed with \blasfeo{}~\cite{Frison2018}, i.e., the LU factorization (\texttt{dgetrf}), triangular solves (\texttt{dtrsv}), and matrix-vector products (\texttt{dgemv}), operating in the panel-major format.
The memory, of size $O(m^2+mn+n^2)$, is computed from the problem dimensions and assigned once to a single preallocated block, so no dynamic memory allocation occurs during the solve.

\section{Numerical results}
\label{sec:results}
All experiments, whose scripts and results are available online\footnote{\url{https://github.com/aghezz1/flex-e-benchmark}}, were run on a workstation with an Intel Xeon W-2225 CPU under Ubuntu~22.04, pinned to one core with turbo boost disabled, i.e., at the base clock of 4.1\,GHz.

\subsection{Random feasibility LPs}
\label{sec:results_lp}
We compare \flexe{} with GLPK~5.0~\cite{GLPK}, HiGHS~1.15~\cite{Huangfu2018}, and Gurobi~13.0~\cite{Gurobi}, all with a zero objective, presolve enabled, and a single thread.
HiGHS and Gurobi select their algorithm automatically, which on these problems is mostly the dual simplex method; GLPK, which has no automatic selection, uses its dual simplex method with a fallback to the primal one.
To make the comparison as fair as possible, all solvers use the same primal feasibility tolerance $10^{-6}$ and dual feasibility tolerance $10^{-7}$, which are the defaults of \flexe{}.
Since each solver measures violations in its own way, e.g., in absolute terms, relative to the bound or the row norm, or on an internally scaled problem, the resulting tests are only approximately equivalent.
The instances are generated as follows.
A point $\bar x$ is drawn uniformly from $[-1,1]^n$, and the generic rows are drawn uniformly from $[-1,1]$ and multiplied with a random mask of fill-in density $\eta$.
For $n_b$ randomly chosen variables and for all generic rows, the lower and upper bounds are placed at a random distance from the values at $\bar x$, which makes the problem feasible; $n_e$ of the generic rows are equalities.
Infeasible instances are obtained by appending 8 rows $C_i x\geq \ell_i$ with $\sum_i C_i=0$ and $\sum_i\ell_i>0$, so that $\lambda=\mathbf{1}$ is a Farkas certificate~\eqref{eq:gamma-cert}.
Each appended row is feasible on its own over the variable box, and $\ell_i$ is chosen such that $\gamma(\mathbf 1)=\sum_i\ell_i$ is only $5\,\%$ of $\sum_i \max_{\ell_x\le x\le u_x} C_ix$, so the problem is barely infeasible and the obvious certificate involves all 8 rows.
We consider two sizes, $(n, n_g, n_b, n_e)=(50,40,30,2)$ and $(200,400,100,20)$, and $\eta\in\{0.05, 0.2\}$, with 100 random instances for each of the 8 combinations of size, density, and feasibility.
We compare solve times, which include presolve but exclude the setup: for \flexe{}, building the Phase-I problem from the dense QP data, and for the other solvers, loading the problem through their matrix interfaces.
Each instance is solved five times, and the minimum time is reported.

\begin{figure}[t]
    \centering
    \includegraphics[width=\columnwidth]{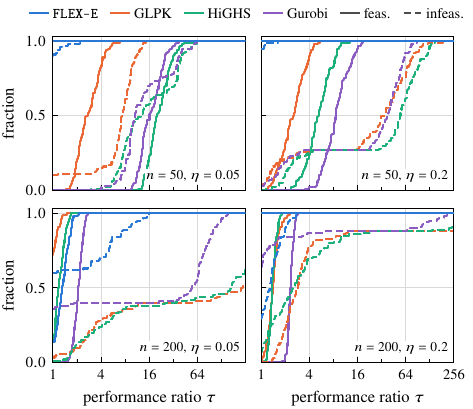}
    \vspace{-5mm}
    \caption{Solve-time performance profiles on the random LPs for each size and density: fraction of instances solved within a factor $\tau$ of the fastest solver, for feasible (solid) and infeasible (dashed) instances.}
    \label{fig:lp_profiles}
\end{figure}

All four solvers classify all 800 instances correctly, and the feasible points returned by GLPK, HiGHS, and Gurobi are verified against the original constraints.
Table~\ref{tab:lp} reports the median runtime and iteration count for each configuration, and Fig.~\ref{fig:lp_profiles} shows performance profiles.
\flexe{} has the lowest median solve time in six of the eight configurations.
On the small instances, it is faster than the fastest competitor by a factor between $2.4$ and $2.7$ on feasible and between $8.1$ and $35$ on infeasible problems.
On the large instances with $\eta=0.05$, the dual phase certifies infeasibility within a median of 4 iterations, $71$ times faster than Gurobi.
The two remaining large configurations show the limits of the dense approach: on feasible sparse instances, GLPK is faster than \flexe{} by a factor of $1.3$, and on infeasible dense instances, Gurobi is faster by a factor of $1.3$, while \flexe{} remains faster on the large, dense feasible instances by a factor of $1.4$.
Fig.~\ref{fig:lp_profiles} shows that the behavior on large infeasible instances is bimodal: when the dual phase finds a certificate within a few iterations, \flexe{} is by far the fastest solver, which happens on 57 of the sparse and 12 of the dense instances; otherwise, the primal Phase~I needs several hundred iterations, and Gurobi is usually faster.

\begin{table}[t]
    \centering
    \caption{Median solve time in ms (median iterations) on random LPs; 100 instances per row. F: feasible, I: infeasible.}
    \label{tab:lp}
    \footnotesize
    \setlength{\tabcolsep}{3pt}
    \input{tables/lp_runtimes_auto_solve.tex}
    \vspace{-5mm}
\end{table}

\subsection{Infeasibility detection in condensed MPC problems}
\label{sec:results_qp}
Next, we evaluate \flexe{} as a feasibility stage for dense QPs obtained by full condensing in \acados{}.
We compare \flexe{} followed by dense HPIPM with dense HPIPM alone, DAQP~\cite{Arnstrom2022} on the condensed QP, and HPIPM, Clarabel~\cite{Goulart2024} and OSQP~\cite{Stellato2020} on the OCP-structured QP, all through their \acados{} interfaces with an iteration limit of 500 (5000 for OSQP).
HPIPM, DAQP, and Clarabel use the same tolerance of $10^{-6}$, although each solver evaluates it in its own way; the \acados{} interface of OSQP limits its convergence tolerance to $10^{-5}$.
Runtimes are measured by the \acados{} timer, including condensing and solver preprocessing, and the minimum over 10 repetitions is reported.

The first test set consists of 69 infeasible QPs: 59 OCP QPs with horizons $N\in[4,200]$, up to 607 variables and 3515 constraints after condensing, and 10 infeasible problems derived from the Hock--Schittkowski test set.
The OCP-structured QPs are obtained by running the OCP test set described in \cite[Sec. 6.4.3]{Kiessling2025} with the \texttt{acados} Byrd-Omojokun SQP solver described in \cite[Ch. 6]{Kiessling2025} while deactivating the watchdog strategy, such that consecutive infeasible QP instances are not avoided.

\begin{figure}[t]
    \centering
    \includegraphics[width=\columnwidth]{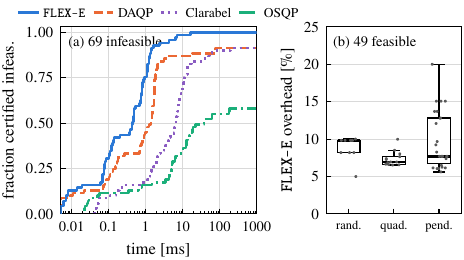}
    \vspace{-4mm}
    \caption{(a) Fraction of the 69 infeasible QPs for which infeasibility is certified within a given time; HPIPM does not certify infeasibility and is omitted. (b) Relative runtime overhead of the \flexe{} stage before dense HPIPM on 49 feasible QPs, per problem family (random, quadrotor, pendulum); boxes show the quartiles and the median, and dots show individual QPs.}
    \label{fig:qp}
    \vspace{-3mm}
\end{figure}

Table~\ref{tab:qp_status} reports the solver statuses.
\flexe{} certifies infeasibility of all 69 problems, with a median of 3 simplex iterations.
HPIPM, applied to either formulation, does not detect infeasibility and terminates with a minimum step size on all problems, which does not distinguish infeasibility from numerical difficulties. %
DAQP detects infeasibility on 63 problems; on 5 problems it stops because its initial working set is overdetermined, which does not prove infeasibility, and on one problem it reaches the iteration limit.
Clarabel detects infeasibility on 63 problems and stops with insufficient progress on the other 6.
OSQP detects infeasibility on 40 problems and reaches the iteration limit on the remaining 29.
Fig.~\ref{fig:qp}a shows the fraction of problems certified infeasible as a function of time.
\flexe{} is the fastest in most cases, with a median time of $0.44$\,ms compared to $0.90$\,ms for DAQP and $6.4$\,ms for Clarabel.

\begin{table}[t]
    \centering
    \caption{Solver statuses and median runtime on 69 infeasible QPs.}
    \vspace{-1mm}
    \label{tab:qp_status}
    \footnotesize
    \setlength{\tabcolsep}{4pt}
    \input{tables/qp_status.tex}
    \vspace{-5mm}
\end{table}

The second test set quantifies the overhead of the feasibility stage on 49 feasible QPs: 10 random OCP QPs ($N=20$), 13 QPs from a quadrotor navigation problem ($N=50$, 220 condensed variables), and 26 QPs from pendulum examples.
Fig.~\ref{fig:qp}b shows the relative runtime overhead per problem family; the median runtime of HPIPM alone is $0.06$\,ms on the random QPs, $0.07$\,ms on the pendulum QPs, and $1.4$\,ms on the quadrotor QPs.
The median relative overhead is $8\,\%$ and at most $20\,\%$; on these problems \flexe{} finds a feasible point within at most 2 simplex iterations.

\section{Conclusions}
We presented \flexe{}, a Phase-I simplex solver for dense linear feasibility problems that exploits the singleton columns of the slack variables to factorize only a reduced block of the basis matrix.
Combined with long-step ratio tests, a short dual phase, and verified Farkas certificates, \flexe{} classified all test problems correctly and was faster than GLPK, HiGHS, and Gurobi on small random LPs and on most medium-sized ones, in particular on infeasible ones.
As a feasibility stage for condensed MPC problems, it certified infeasibility of all problems in our test set, for which HPIPM only reports a failure, at a median overhead of $8\,\%$ on feasible problems.
Future work includes warm starting the subsequent QP solver and reusing the basis across MPC iterations.

\bibliography{squeezed_syscop,squeezed_additional_lib}

\end{document}

%% file: wordings.tex
\usepackage{acronym}

\newacro{OCP}{optimal control problem}
\newacro{MPC}{model predictive control}
\newacro{RTI}{real-time iteration}
\newacro{RL}{reinforcement learning}
\newacro{QP}{quadratic programming}
\newacro{SQP}{sequential quadratic programming}
\newacro{CLC}{closed-loop costing}
\newacro{MDP}{Markov decision process}
\newacro{PPO}{proximal policy optimization}
\newacro{NLP}{nonlinear programming}
\newacro{GGN}{generalized Gauss-Newton}
\newacro{KKT}{Karush-Kuhn-Tucker}
\newacro{ODE}{ordinary differential equation}
\newacro{PEPT}{policy-enhanced partial tightening}
\newacro{PT}{partial tightening}

%% file: tables/lp_runtimes_auto_solve.tex
\begin{tabular}{@{}ccc@{\hspace{4pt}}|rrrr@{}}
\toprule
$n$/$n_g$ & $\eta$ & & \multicolumn{1}{c}{\flexe} & \multicolumn{1}{c}{GLPK} & \multicolumn{1}{c}{HiGHS} & \multicolumn{1}{c}{Gurobi} \\
\midrule
\multirow{4}{*}{\shortstack{50/\\40}} & 0.05 & F & \textbf{0.02} (11) & 0.05 (9) & 0.36 (9) & 0.29 (3) \\
 & 0.05 & I & \textbf{0.01} (2) & 0.06 (8) & 0.10 (0) & 0.07 (0) \\
 & 0.2 & F & \textbf{0.09} (25) & 0.22 (26) & 0.45 (31) & 0.79 (50) \\
 & 0.2 & I & \textbf{0.02} (4) & 0.57 (64) & 0.85 (74) & 0.53 (28) \\
\midrule
\multirow{4}{*}{\shortstack{200/\\400}} & 0.05 & F & 21.9 (315) & \textbf{16.5} (284) & 19.4 (318) & 33.9 (538) \\
 & 0.05 & I & \textbf{0.10} (4) & 31.1 (452) & 25.8 (365) & 6.80 (150) \\
 & 0.2 & F & \textbf{37.7} (410) & 51.6 (348) & 51.9 (398) & 87.1 (638) \\
 & 0.2 & I & 30.9 (352) & 56.1 (400) & 45.2 (261) & \textbf{23.2} (255) \\
\bottomrule
\end{tabular}

%% file: tables/qp_status.tex
\begin{tabular}{@{}lrrrrr@{}}
\toprule
solver & infeas. & max it. & min step & other & time [ms] \\
\midrule
\flexe + dense HPIPM & 69 & 0 & 0 & 0 & 0.44 \\
DAQP & 63 & 1 & 0 & 5 & 0.90 \\
Clarabel & 63 & 0 & 6 & 0 & 6.42 \\
OSQP & 40 & 29 & 0 & 0 & 18.79 \\
dense HPIPM & 0 & 0 & 69 & 0 & 2.53 \\
OCP HPIPM & 0 & 0 & 69 & 0 & 2.40 \\
\bottomrule
\end{tabular}